\documentclass[oneside, a4paper,reqno]{amsart}
\usepackage{pdfsync}
\IfFileExists{stmaryrd.sty}{\usepackage{stmaryrd}}{}
\usepackage{mathrsfs}
\usepackage{multicol}
\usepackage{amsmath, amsthm, amscd, amssymb, latexsym, eucal}
\usepackage[all]{xy}
\def\serieslogo@{} \def\@setcopyright{} \makeatother

\usepackage{multienum}

\usepackage{hyperref}
\usepackage{color}
\usepackage{cite}

\hypersetup{colorlinks=true,
	breaklinks=true,
	linkcolor=blue,    
	bookmarks=true,
	pageanchor=true}

\makeatletter
\renewcommand*\env@matrix[1][c]{\hskip -\arraycolsep
	\let\@ifnextchar\new@ifnextchar
	\array{*\c@MaxMatrixCols #1}}
\makeatother

\usepackage{color}

\usepackage[colorinlistoftodos]{todonotes}

\numberwithin{equation}{section}
\newtheorem{thm}{Theorem}[section]
\newtheorem{cor}[thm]{Corollary}
\newtheorem{lem}[thm]{Lemma}
\newtheorem{prop}[thm]{Proposition}

\theoremstyle{definition}

\newtheorem{exam}[thm]{Example}

\newcommand{\lxr}{\longrightarrow}

\newsavebox{\proofbox}
\savebox{\proofbox}{\begin{picture}(7,7)%
	\put(0,0){\framebox(7,7){}}\end{picture}}
	
\begin{document}

\vskip 10pt

\title[Hurwitz series rings]{Gorensteiness and quasi-hereditariness on Hurwitz polynomials rings}
\author{Nan Gao$^{*}$, Xu-Sheng Yu}

\address{Nan Gao  \email{nangao@shu.edu.cn}  \ Department of mathematics, Shanghai University, Shanghai, China, 200444;
2.Newtouch Center for Mathematics of Shanghai University, Shanghai, China, 200444}

\address{Xu-Sheng Yu \email{xusheng-yu@shu.edu.cn}  \ Department of Mathematics, Shanghai University, Shanghai 200444, PR China}

\thanks{* is the corresponding author.}

\thanks{This work was supported by the National Natural Science Foundation of China (Grant No. 12271333).}

\date{\today}

\begin{abstract}\  In order to know more information on Hurwitz polynomials rings, we characterize the dominant dimension of a Hurwitz polynomials ring, also  give the criterion on when it is  Gorenstein and quasi-hereditary. We construct the relationship
 between their bounded derived categories and their singularity categories.

\vskip15pt

\noindent 2020 Mathematical Subject Classification. \ 16E35, 18G30.

\vskip5pt

\noindent  Key words: Hurwitz series ring; Triangular coefficient matrix ring; Dominant dimension; Gorenstein algebra; Quasi-hereditary algebra;
Derived category; Singularity category.
\end{abstract}

\maketitle

\section{\bf Introduction and preliminaries}\

\vskip 10pt

As early as 1899, Hurwitz \cite{H99} had already involved the related combinatorial structure when studying the product of formal numbers. In 1974, Fliess \cite{F74} published the work on various products of formal numbers (including Hurwitz-type products). However, it was not until Keigher \cite{K75, K97} in 1997 that such series were given a strict ring theory structure on arbitrary exchange rings for the first time. The motivation of this work comes from the intersection of differential algebra and formal power series theory. Keigher and Pritchard \cite{KP00} further developed the theory of ``Hurwitz series as formal functions" in 2000, treating Hurwitz series as formal functions, and exploring its explanation in differential geometry and formal analysis.

\vskip 10pt

Specially, {\it the ring $R_{H}[x]$ of Hurwitz series over a ring $R$} is defined as follows: the elements of $R_{H}[x]$ are functions $f: \mathbb{N}\lxr R$, where $\mathbb{N}$ is the set of all non-negative integers. The operation addition in $R_{H}[x]$ is performed component-wise, whereas the multiplication is defined for each $f, g\in R_{H}[x]$ thus:
 $$(fg)(m)= \Sigma_{i=1}^{m}\dbinom{m}{i}f(i)g(m-i),$$ for every $m\in \mathbb{N}$.
It is straightforward to verify via concrete technical computations that the set $R_{H}[x]$ actually is a ring. 
Let ${\rm supp}(f)$ denote the support of $f\in R_{H}[x]$, that is, ${\rm supp}(f) = \{i\in \mathbb{N}|f(i)\neq 0\}$.
Denote by $\Pi(f)$  the minimal element in ${\rm supp}(f)$, and by $\Delta(f)$ the maximal element in ${\rm supp}(f)$ if it certainly exists. So, the ring $R_{h}[x]$ of Hurwitz polynomials over $R$ is a subring of $R_{H}[x]$ consisting of all elements $f\in R_{H}[x]$ for which $\Delta(f)<\infty$.

\vskip 10pt

Following Danchev-Karamali-Hosseinnezhad-Hasanzadeh \cite{DKHH25},  a {\it triangular coefficient matrix ring} is the set of all triangular matrices with point-wise addition and multiplication stated by $$(a_{ij})(b_{ij}) = (c_{ij})\ {\rm for}\ {\rm all}\ a_{ij}, b_{ij} \in R,$$\\where $$c_{ij} = \sum_{k = i}^{j}\dbinom{j - i}{k - i}a_{ik}b_{kj},$$\\
for each $i \leqslant j,$ and $c_{ij} = 0$ for each $i > j$.  We denote this ring by $\widehat{H}_n(R)$. Now consider the  subring:
$$H_{n}(R)=
\left(
\begin{matrix}
	a_{1} & a_{2} & a_{3} & \cdots & a_{n} \\
	0 & a_{1} & a_{2} & \cdots & a_{n-1} \\
   0 & 0 & a_{1} & \cdots & a_{n-2} \\
   \vdots & \vdots & \vdots & \vdots &\\
   0 & 0 & 0 & \cdots & 0
\end{matrix}
\right),$$
where all elements of $H_{n}(R)$ can be designed by $(a_{1}, a_{2}, \cdots, a_{n})$. The operation addition
in $H_{n}(R)$ is performed component-wise, while the multiplication is defined for every
two elements $A=(a_{1}, a_{2}, \cdots, a_{n})$ and $B=(b_{1}, b_{2}, \cdots, b_{n})$ as follows:
$$(AB)(m)=\Sigma_{i=0}^{m-1}\dbinom{m - 1}{i}a_{i+1}b_{m-i-1}$$

It can be easily be checked when $n=2$, the multiplication is simply the usual multiplication of the matrix. Notice that if $R$ is an artin algebra, then $H_{2}(R)$ is an artin algebra.

\vskip 10pt

 We mention that there exists a ring isomorphism
 $$\phi: R_{h}[x]/\langle x^{n}\rangle\lxr H_{n}(R)$$
 defined by
 $$\phi(\Sigma_{i=0}^{n-1}a_{i}x^{i})=(a_{0}, a_{1}, a_{2}, \cdots, a_{n-1})$$
 where $a_{i}\in R$ and $\langle x^{n}\rangle$ is the ideal of $R_{h}[x]$ generated by $x^{n}$.

 \vskip 10pt

Recall that the dominant dimension of an algebra reflects how far the algebra is away from being self-injective, while the latter forms an important class of algebras in the representation theory of algebras
and has many significant applications in topology, see \cite{K04, SY11}.

\vskip 10pt

The theory of quasi-hereditary algebras has been extensively studied since its introduction by E.Cline, B.Parshall, and L.Scott in their seminal paper \cite{CPS88} in 1988. Quasi-hereditary algebras are ubiquituous in representation theory. For example, they appear as Schur algebras in the representation theory of the symmetric group, as q-Schur algebras in the context of finite groups of Lie type, and more generally hereditary algebras  and algebras of global dimension two are quasi-hereditary.

\vskip 10pt

Gorenstein homological algebra is an advanced branch of algebra that refines classical homological methods by introducing Gorenstein projective (resp. injective, flat) modules \cite{EJ95}. These concepts extend traditional notions, providing more nuanced criteria for module regularity and stability across both commutative and non-commutative rings. Central to this framework is the study of exact sequences and acyclic complexes that illuminate the deep structural properties of modules, thereby affording a robust language with which to analyse complex algebraic systems. The theory has seen widespread applications, influencing fields as diverse as representation theory and algebraic geometry, and continues to offer insights into the interplay between algebraic structures and homological invariants.

\vskip 10pt

Derived categories were introduced by A.Grothendieck  and J.-L.Verdier around 1960, and were first published in the book \cite{H66} by R.Hartshorne.
The basic idea was that they realized that the derived functors of classical homological algebra.

\vskip 10pt

In this paper, we deeply investigate the homological properties of $R_{h}[x]/\langle x^{2}\rangle$ such as the dominant dimension, Gorensteiness and quasi-hereditariness. Moreover, we show the relationship between the bounded derived category of $R_{h}[x]/\langle x^{2}\rangle$ and $R$. 

\vskip 10pt

In the present article, all rings are assumed to be artin algebras and all modules are finitely-generated. In addition, the underlying ring $R$ of $R_{h}[x]/\langle x^{2}\rangle$ is assumed to be commutative. We denote by $R\mbox{-}{\rm mod}$
the category of finitely-generated $R$-modules over an artin algebra $R$, and by $R\mbox{-}{\rm proj}$ the full subcategory of finitely-generated pojective $R$-modules.

\vskip 20pt

\section{\bf Characterising the relationship between $R$ and $R_{h}[x]/\langle x^{2}\rangle$}\

In this section, we establish adjoint pairs between the module categories of the ring $R$ and $R_{h}[x]/\langle x^{2}\rangle$, which play
crucial roles in characterising some homological properties of $R_{h}[x]/\langle x^{2}\rangle$.

\vskip 10pt

We can construct two functors between the category $R\mbox{-}{\rm mod}$ and $H_2(R)\mbox{-}{\rm mod}$. Especially,
the functor $F: H_2(R)\mbox{-}{\rm mod} \rightarrow R\mbox{-}{\rm mod}$ is defined as $M \mapsto M$, where $M$ can be considered as a $R\mbox{-}{\rm mod}$ by $rm:=
\left(
\begin{matrix}
	r & 0 \\
	0 & r
\end{matrix}
\right)m$, and the functor $G: R\mbox{-}{\rm mod} \rightarrow H_2(R)\mbox{-}{\rm mod}$ is defined as $N \mapsto N$, where  $N$ can be considered as a $H_2(R)\mbox{-}{\rm mod}$ by $\left(
\begin{matrix}
	a & b \\
	0 & a
\end{matrix}
\right)n := an$.

\vskip 10pt

\begin{prop}\
\label{exact}
The functors $F$ and $G$ are exact such that $(F,G)$ and $(G,F)$ are both adjoint pairs. Consequently, they induce an adjoint triple, still denoted by  $(G, F, G)$, between  $R\mbox{-}{\rm mod}$ and $R_{h}[x]/\langle x^{2}\rangle\mbox{-}{\rm mod}$ as follows:
\[
\xymatrix@C=0.5cm{
&&&
R_{h}[x]/\langle x^{2}\rangle\mbox{-}{\rm mod}\ar[rrr]^{F}   &&&
R\mbox{-}{\rm mod}.\ar @/_1.5pc/[lll]_{G}  \ar @/^1.5pc/[lll]^{G}
 }
\]
\begin{proof} \ First we show that $(F,G)$ is an adjoint pair. For every $X\in H_2(R)\mbox{-}{\rm mod}, Y\in R\mbox{-}{\rm mod}$, consider the following map:
$${\rm Hom}_{R}(F(X), Y) \rightarrow {\rm Hom}_{H_2(R)}(X, G(Y)), \ f \mapsto \bar{f},$$
where $\bar{f}$ is defined by $\bar{f}(\left(
	\begin{matrix}
		a & b \\
		0 & a
	\end{matrix}
	\right)x):= af(x)$. We claim that $\bar{f}$ is well-defined. Indeed, for any $x\in X$, \  $\bar{f}(x)= \bar{f}(\left(
	\begin{matrix}
		1 & 0 \\
		0 & 1
	\end{matrix}
	\right)x)= f(x)$, and moreover, $\left(
	\begin{matrix}
		a & b \\
		0 & a
	\end{matrix}
	\right)\bar{f}(x)= af(x) =\bar{f}(\left(
	\begin{matrix}
		a & b \\
		0 & a
	\end{matrix}
	\right)x)$. This shows that $\bar{f}$ is a $H_2(R)$-homomorphism.

\vskip 5pt

On the other hand, consider the following map:
$${\rm Hom}_{H_2(R)}(X, G(Y)) \rightarrow {\rm Hom}_{R}(F(X), Y), \  g\mapsto \tilde{g}$$
 where $\tilde{g}(x) := g(x)$.  We claim that $\tilde{g}$ is well-defined. Indeed, for every $r\in R, \ \tilde{g}(rx)= \tilde{g}(\left(
	\begin{matrix}
		r & 0 \\
		0 & r
	\end{matrix}
	\right)x)= g(\left(
	\begin{matrix}
		r & 0 \\
		0 & r
	\end{matrix}
	\right)x)= \left(
	\begin{matrix}
		r & 0 \\
		0 & r
	\end{matrix}
	\right)g(x)= r\tilde{g}(x)$.  This shows that $\tilde{g}$ is a $R$-homomorphism.

\vskip 5pt

Since $\tilde{\bar{f}}=f$ and $\bar{\tilde{g}}=g$,  above maps induce the isomorphism
$${\rm Hom}_{H_2(R)}(X, G(Y)) \stackrel{\cong}{\longrightarrow} {\rm Hom}_{R}(F(X), Y).$$

\vskip 5pt

Next, we show that $(G,F)$ is also an adjoint pair. For every $M \in R\mbox{-}{\rm mod}, N\in H_2(R)\mbox{-}{\rm mod}$,
consider the following map:
$${\rm Hom}_{H_2(R)}(G(M), N) \rightarrow {\rm Hom}_{R}(M, F(N)), \ s\mapsto \bar{s},$$
where $\bar{s}(m):= s(m)$. We claim $\bar{s}$ is well-defined. Indeed, for every $r_1\in R$, \
$r_1\bar{s}(m)= \left(
	\begin{matrix}
		r_1 & 0 \\
		0 & r_1
	\end{matrix}
	\right)s(m)= s( \left(
	\begin{matrix}
		r_1 & 0 \\
		0 & r_1
	\end{matrix}
	\right)m)= \bar{s}({r_1}m)$. This shows that $\bar{s}$ is a $R$-homomorphism.

\vskip 5pt

On the other hand, consider the following map:
$${\rm Hom}_{R}(M, F(N)) \rightarrow {\rm Hom}_{H_2(R)}(G(M), N), \ t \mapsto \tilde{t},$$
where $\tilde{t}(m_1):=t(m_1)$ with $t(m_1)\in GF(N)$. We claim that $\tilde{t}$ is well-defined.
Indeed, for any $\left(
	\begin{matrix}
		a_1 & b_1 \\
		0 & a_1
	\end{matrix}
	\right) \in H_2(R),$ we have $\tilde{t}(\left(
	\begin{matrix}
		a_1 & b_1 \\
		0 & a_1
	\end{matrix}
	\right)m_1)= t({a_1}m_1)$ and $\left(
	\begin{matrix}
		a_1 & b_1 \\
		0 & a_1
	\end{matrix}
	\right)\tilde{t}(m_1)= \left(
	\begin{matrix}
		a_1 & b_1 \\
		0 & a_1
	\end{matrix}
	\right)t(m_1)= {a_1}t(m_1)= t({a_1}m_1).$  This shows that $\tilde{t}$ is a $H_2(R)$-homomorphism.

\vskip 5pt

Since $\tilde{\bar{s}}=s$ and $\bar{\tilde{t}}=t$, above maps induce the isomorphism
$${\rm Hom}_{H_2(R)}(G(M), N) \stackrel{\cong}{\longrightarrow} {\rm Hom}_{R}(M, F(N)).$$

\vskip 5pt

As mentioned in the introduction, there exists a ring isomorphism
 $$\phi: R_{h}[x]/\langle x^{2}\rangle\lxr H_{2}(R)$$
which yields a Morita equivalence between $H_2(R)\mbox{-}{\rm mod}$ and $R_{h}[x]/\langle x^{2}\rangle\mbox{-}{\rm mod}$.
This completes the proof.
\end{proof}
\end{prop}

\vskip 10pt

\section{\bf Dominant dimension, Gorenstein and quasi-hereditary properties}\

In the section, we investigate the homological properties of $R_{h}[x]/\langle x^{2}\rangle$ including the dominant dimension, Gorenstein and quasi-hereditary properties.

\vskip 10pt

\begin{lem}\
 \label{adjoint}
Let $\mathcal{A}$ and $\mathcal{B}$ be abelian categories. Assume that $F: \mathcal{A} \rightarrow \mathcal{B}$ is a functor with a right adjoint $G$. The following hold.

\vskip 5pt

\begin{enumerate}
\item [(a)] If $F$ is an exact functor, then $G$ preserves injective objects.

\vskip 5pt

\item[(b)] If $G$ is an exact functor, then $F$ preserves projective objects.
\end{enumerate}
\end{lem}

\vskip 10pt

\subsection{\bf Dominant dimension}\ In this subsection, we show the relationship between the dominant dimension of $R$ and $R_{h}[x]/\langle x^{2}\rangle$.

\vskip 5pt

We first recall that the {\it dominant dimension} of a $R$-module $M$, which we denote by domdim$M$, is the maximal number $t$ (or $\infty$) having the property that if $0 \rightarrow M \rightarrow I_0 \rightarrow I_1 \rightarrow \cdots \rightarrow I_t \rightarrow \cdots$ is a minimal injective resolution of $M,$ then $I_j$ is projective for all $j < t$ (or  $\infty$). We set domdim$M$ = 0 if the injective hull $I_0$ of $M$ is not projective, or equivalently if $M$ is not a submodule of a module that is both projective and injective. We write domdim$R$ = domdim$_{R}R.$

\vskip 10pt

\begin{thm}\ The following statements hold.

\vskip 5pt

\begin{enumerate}
\item [(1)] ${\rm domdim}_{R_{h}[x]/\langle x^{2}\rangle}R ={\rm domdim}R$.

\vskip 5pt

\item[(2)] ${\rm domdim}R_{h}[x]/\langle x^{2}\rangle \leqslant {\rm domdim}_{R_{h}[x]/\langle x^{2}\rangle}R$.

\vskip 5pt

\item[(3)] ${\rm domdim}R \leqslant {\rm domdim}_{R}R_{h}[x]/\langle x^{2}\rangle.$
\end{enumerate}
As a consequence, 
$${\rm domdim}R_{h}[x]/\langle x^{2}\rangle \leqslant {\rm domdim}_{R_{h}[x]/\langle x^{2}\rangle}R ={\rm domdim}R\leqslant {\rm domdim}_{R}R_{h}[x]/\langle x^{2}\rangle.$$
\begin{proof}\ (1) \  Consider the minimal injective resolution of the left regular module $_RR$ as follows:
$$0 \longrightarrow {_R}R \longrightarrow {_R}I_0 \longrightarrow { _R}I_1 \longrightarrow {_R}I_2 \longrightarrow \cdots.$$
Applying the exact functor $G$ to it, we get an injective resolution of $_{R_{h}[x]/\langle x^{2}\rangle}R$ by Lemma~\ref{adjoint}. This means that ${\rm domdim}_{R_{h}[x]/\langle x^{2}\rangle}R \geqslant \rm{domdim}_{R}R.$

\vskip 5pt

Consider the minimal injective resolution of  $_{R_{h}[x]/\langle x^{2}\rangle}R$ as follows:
$$0\rightarrow {_{R_{h}[x]/\langle x^{2}\rangle}R} \longrightarrow{_{R_{h}[x]/\langle x^{2}\rangle}J_0} \longrightarrow {_{R_{h}[x]/\langle x^{2}\rangle}J_1} \longrightarrow {_{R_{h}[x]/\langle x^{2}\rangle}J_2} \longrightarrow \cdots. $$
Denoted by $\ast_{R}$ the action of $R$-module $FG(R),$ and by $\bullet_{R}$ the action of $R$-module $R.$
we have the natural transformation $\eta : FG(R) \rightarrow R, \ r \mapsto r$ is an isomorphism. Indeed, for all $a \in R, \ \eta(a \ast_{R} r) = a \ast_{R} r=a \bullet_{R} r = a \bullet_{R} \eta(r).$  Applying the exact functor $F$ to it, we get that ${\rm domdim}_{R}R \geqslant {\rm domdim}_{R_{h}[x]/\langle x^{2}\rangle}R.$

\vskip 5pt

 Now we prove (2), and (3) can be similarly proved. Since $G$ preserves the projective modules, it follows that $R$ is a finitely generated projective $H_2(R)$-module. Hence the inequality can be obtained directly from the fact that the dominant dimension of a direct summand of one module is greater than the dominant dimension of the module itself. Thus, 
 $${\rm domdim}R_{h}[x]/\langle x^{2}\rangle \leqslant {\rm domdim}_{R_{h}[x]/\langle x^{2}\rangle}R ={\rm domdim}R\leqslant {\rm domdim}_{R}R_{h}[x]/\langle x^{2}\rangle.$$
\end{proof}
\end{thm}

\vskip 10pt

\subsection{\bf Gorenstein modules}\ In this subsection, we show that $R_{h}[x]/\langle x^{2}\rangle$ is a Gorenstein algebra if and only if $R$ is a Gorenstein algebra.

\vskip 10pt

Following \cite{EJ95}, a module $M$ in $R\mbox{-}{\rm mod}$ is {\it Gorenstein-projective} if there is a totally acyclic complex
$$\cdots\lxr P^{-1}\lxr P^{0}\stackrel{d^{0}}{\lxr} P^{1}\lxr \cdots$$
of projective $R$-modules, such that $M\cong {\rm Ker} d^{0}$. Denoted by $R\mbox{-}{\rm Gproj}$ the category of Gorenstein-projective $R$-modules.
The exact sequence $$0\lxr G_{n}\lxr \ldots\lxr G_{1} \lxr G_{0}\lxr M\lxr 0$$  is called a {\it Gorenstein-projective resolution} of  $R$-module $M$ of length $n$ for some nonnegative integer $n$, if each $G_{i}$ is Gorenstein-projective and $0\lxr {\rm Hom}_{R}(G, G_{n})\lxr \cdots \lxr {\rm Hom}_{R}(G,G_{0}) \lxr {\rm Hom}_{R}(G,M)\lxr 0$ is exact for any Gorenstein-projective module $G$.
The {\it Gorenstein-projective dimension}, ${\rm Gpd}M$, of $M$ is defined as the smallest integer $n\geq 0$ such that $M$ has a Gorenstein-projective resolution of length $n$. Denoted by $\mathcal{G}p^{<\infty}(R)$ the category of $R$-modules having finite Gorenstein-projective dimension.

\vskip 5pt

An artin algebra $R$ is {\it Gorenstein} (\cite{H91}) provided that the regular module $R$ has finite injective dimension on both sides, this is, ${\rm id}{_{R}R}<\infty$ and ${\rm id}{R_{R}}<\infty$.

\vskip 10pt

\begin{thm}\ The following statements hold.

\vskip 5pt

\begin{enumerate}
\item [(1)] The functors $F$ and $G$ preserve Gorenstein-projective modules. Consequently, $F$ and $G$ induce
 adjoint pairs $(\widetilde{F}, \widetilde{G})$ and $(\widetilde{G}, \widetilde{F})$ between their respective stable categories as follows:
\[
\xymatrix@C=0.5cm{
&&&
R_{h}[x]/\langle x^{2}\rangle\mbox{-}\underline{{\rm Gproj}}\ar[rrr]^{\widetilde{F}}   &&&
R\mbox{-}\underline{{\rm Gproj}}\ar @/_1.5pc/[lll]_{\widetilde{G}}  \ar @/^1.5pc/[lll]^{\widetilde{G}}
 }
\]

\vskip 5pt

\item[(2)] The functors $F$ and $G$ induce  the adjoint triple $(\overline{G}, \overline{F}, \overline{G})$ as follows:
\[
\xymatrix@C=0.5cm{
&&&
\mathcal{G}p^{<\infty}(R_{h}[x]/\langle x^{2}\rangle)\ar[rrr]^{\overline{F}}   &&&
\mathcal{G}p^{<\infty}(R)\ar @/_1.5pc/[lll]_{\overline{G}}  \ar @/^1.5pc/[lll]^{\overline{G}}
 }
\]
\vskip 5pt

\item[(3)] $R_{h}[x]/\langle x^{2}\rangle$ is a Gorenstein algebra if and only if $R$ is a Gorentein algebra.
\end{enumerate}
\begin{proof}\ 	(1) \ For an arbitrary Gorenstein-projective $R_{h}[x]/\langle x^{2}\rangle$-module $M$, let $$P^{\bullet}:=\cdots \longrightarrow P_{-1} \stackrel{d_{-1}}{\longrightarrow} P_0 \stackrel{d_{0}}{\longrightarrow} P_1 \stackrel{d_{1}}{\longrightarrow} P_2 \longrightarrow \cdots$$
be the totally acyclic complex such that $M\cong {\rm Im}d_0.$ Applying the exact functor $F$ to it, we have that $F(P^{\bullet})$ is an exact sequence of projective $R_{h}[x]/\langle x^{2}\rangle\mbox{-}$modules such that $F(M)\cong {\rm Im}F(d_0)$ by Lemma~\ref{adjoint}.

\vskip 5pt

Let $Q\in R\mbox{-}{\rm proj}$. Then the sequence ${\rm Hom}_{R}(F(P^{\bullet}), Q)$ is exact by the adjoint isomorphism ${\rm Hom}_R(F(P_i), Q) \cong {\rm Hom}_{R_{h}[x]/\langle x^{2}\rangle}(P_i, G(Q))$ following from Proposition~\ref{exact}. Thus $F(P^{\bullet})$ is a totally acyclic complex and $F(M)$ is a Gorenstein-projective $R$-modules. This
shows that $F$ induces the functor $$\widetilde{F}: R_{h}[x]/\langle x^{2}\rangle\mbox{-}{\rm Gproj}\longrightarrow R\mbox{-}{\rm Gproj}.$$

\vskip 5pt

For an arbitrary Gorenstein-projective $R$-module $N$, let $$Q^{\bullet}:=\cdots \longrightarrow Q_{-1} \stackrel{d_{-1}}{\longrightarrow} Q_0 \stackrel{d_{0}}{\longrightarrow} Q_1 \stackrel{d_{1}}{\longrightarrow} Q_2 \longrightarrow \cdots$$
be the totally acyclic complex such that $N\cong {\rm Im}d_0.$ Applying the exact functor $G$ to it, we have that $G(Q^{\bullet})$ is an exact sequence of projective $R\mbox{-}$modules such that $G(N)\cong {\rm Im}G(d_0)$  again by Lemma~\ref{adjoint}.

\vskip 5pt

Let $P\in R_{h}[x]/\langle x^{2}\rangle\mbox{-}{\rm proj}$. Then the sequence ${\rm Hom}_{R_{h}[x]/\langle x^{2}\rangle}(G(Q^{\bullet}), P)$ is exact by the adjoint isomorphism ${\rm Hom}_{R_{h}[x]/\langle x^{2}\rangle}(G(Q_i), P) \cong {\rm Hom}_R(Q_i, F(P))$ following from Proposition~\ref{exact}. Thus $G(Q^{\bullet})$ is a totally acyclic complex and $G(N)$ is a Gorenstein-projective $R$-modules. This shows that $G$ induces the functor
$$\widetilde{G}: R\mbox{-}{\rm Gproj}\longrightarrow R_{h}[x]/\langle x^{2}\rangle\mbox{-}{\rm Gproj}.$$

\vskip 5pt

Thus we complete the proof of (1) by Proposition~\ref{exact} and Lemma~\ref{adjoint}.

\vskip 5pt

(2) \ Let $0\lxr G_{n}\lxr \ldots\lxr G_{1} \lxr G_{0}\lxr M\lxr 0$ be a Gorenstein-projective resolution of a $R_{h}[x]/\langle x^{2}\rangle$-module $M$.
Applying the functor $F$ to it, we get a Gorenstein-projective resolution $0\lxr F(G_{n})\lxr \ldots\lxr F(G_{1}) \lxr F(G_{0})\lxr F(M)\lxr 0$ of a $R$-module $F(M)$. This implies that $F$ induces a functor $\overline{F}: \mathcal{G}p^{<\infty}(R_{h}[x]/\langle x^{2}\rangle)\longrightarrow \mathcal{G}p^{<\infty}(R)$.
The case of the functor $G$ can be similarly proved.

\vskip 5pt

(3) \ Let $R$ be an $n$-Gorenstein algebra. Since $R_{h}[x]/\langle x^{2}\rangle$ is projective as a left $R$-module, there exists
an injective resolution of the left $R$-module $R_{h}[x]/\langle x^{2}\rangle$ as follows:
$$0 \rightarrow {_{R}R_{h}[x]/\langle x^{2}\rangle}\longrightarrow {_{R}I_0} \longrightarrow{_{R}I_1}\longrightarrow \cdots \longrightarrow {_{R}I_n} \longrightarrow 0.$$
Applying the functor $G$ to it, we obtain the following exact sequence:
$$0 \rightarrow {_{R_{h}[x]/\langle x^{2}\rangle}R_{h}[x]/\langle x^{2}\rangle}\longrightarrow {_{R_{h}[x]/\langle x^{2}\rangle}I_0} \longrightarrow \cdots\longrightarrow {_{R_{h}[x]/\langle x^{2}\rangle}I_n} \longrightarrow 0.$$
Since each $I_{i}$ is injective as a left $R_{h}[x]/\langle x^{2}\rangle$-module, it follows that $${\rm id}{_{R_{h}[x]/\langle x^{2}\rangle}R_{h}[x]/\langle x^{2}\rangle}\leq n.$$
By similar arguments we have that ${\rm id}R_{h}[x]/\langle x^{2}\rangle_{{R_{h}[x]/\langle x^{2}\rangle}}\leq n$. Thus $R_{h}[x]/\langle x^{2}\rangle$ is Gorenstein.

\vskip 5pt

Now let $R_{h}[x]/\langle x^{2}\rangle$ be an $n$-Gorenstein algebra. Since $R$ is projective as a left $R_{h}[x]/\langle x^{2}\rangle$-module, there exists
an injective resolution of the left $R_{h}[x]/\langle x^{2}\rangle$-module $R$ as follows:
$$0\longrightarrow{_{R_{h}[x]/\langle x^{2}\rangle}R}\longrightarrow {_{R_{h}[x]/\langle x^{2}\rangle}E_0}\longrightarrow {_{R_{h}[x]/\langle x^{2}\rangle}E_1}\longrightarrow \cdots \longrightarrow {_{R_{h}[x]/\langle x^{2}\rangle}E_n} \longrightarrow 0.$$
Applying the functor $F$ to it, we obtain the following exact sequence:
$$0 \longrightarrow{_{R}R}\longrightarrow {_{R}E_0} \longrightarrow {_{R}E_1}\longrightarrow \cdots\longrightarrow {_{R}E_n} \longrightarrow 0.$$
Since each $E_{i}$ is injective as a left $R$-module, it follows that ${\rm id}{_{R}R}\leq n$. By similar arguments we have that ${\rm id}R_{R}\leq n$. Thus $R$ is Gorenstein.
\end{proof}
\end{thm}

\vskip 10pt

\subsection{\bf Quasi-hereditary property}\ In this subsection, we show that $R_{h}[x]/\langle x^{2}\rangle$ is a quasi-hereditary algebra if and only if $R$ is a quasi-hereditary algebra.

\vskip 10pt

Assume that $\Lambda$ is the indexing set of the isomorphism classes of simple $R$-modules, and $\trianglelefteq$ is a partial order on $\Lambda$. For $i\in \Lambda$, define the {\it standard $R$-module} $\Delta(i)$ to be the maximal quotient module of $P(i)$ such that each composition factor $S(j)$ satisfies $j\ntrianglelefteq i$. Recall from \cite{CPS88} that the pair $(R, \trianglelefteq)$ is  a {\it quasi-hereditary algebra} if it satisfies the following conditions:
(1)\ $[\Delta(i): S(i)]=1$, for each $i\in \Lambda$ and simple $R$-module $S_{i}$.
(2)\ For each $i\in \Lambda$, the canonical short exact sequence $0\lxr K(i)\lxr P(i)\lxr \Delta(i)\lxr 0$ has $K(i)\in \mathcal{F}(\Delta(\vartriangleright i))$, where $P_{i}$ is a projective $R$-module.

\vskip 10pt

\begin{thm}\ The algebra $R_{h}[x]/\langle x^{2}\rangle$ is a quasi-hereditary algebra if and only if $R$ is a quasi-hereditary algebra.
\begin{proof}\ We first claim that the adjoint pair $(F, G)$ establishes a one-one correspondence between  the isomorphism classes
of simple modules:
$$\{{_{R}S(i)}|i\in \Lambda\}\longleftrightarrow \{{_{R_{h}[x]/\langle x^{2}\rangle}L(j)}|j\in \Lambda^{\prime}\}.$$
Indeed, each $G(S(i))$ is the simple $R_{h}[x]/\langle x^{2}\rangle$-module. Otherwise, let $L(j)\subseteq G(S(i))$ be a simple submodule.
Then $F(L(j))\subseteq FG(S(i))=S(i)$ and so $L(j)=GF(L(j))=G(S(i))$. Similarly, we can see that each $F(L(j))$ is the simple $R$-module.

\vskip 5pt

Then, we claim that the adjoint pair $(F, G)$ establishes a one-one correspondence between  the isomorphism classes
of standard modules:
$$\{{_{R}\Delta(i)}|i\in \Lambda\}\longleftrightarrow \{{_{R_{h}[x]/\langle x^{2}\rangle}\Delta^{\prime}(i)}|i\in \Lambda\}.$$
Indeed, assume that $R$ is a quasi-hereditary algebra with standard modules $\{\Delta(i)|i\in \Lambda\}$. Then there exists a short exact sequence
$$0\lxr K(i)\lxr P(i)\lxr \Delta(i)\lxr 0$$
in $R\mbox{-}{\rm mod}$ such that $K(i)\in \mathcal{F}(\Delta(\vartriangleright i))$ and $\Delta(i)$ has composition factors $S(j)$ with $j\ntrianglelefteq i$. Since $G$ is an exact functor, it follows that there exits the following short exact sequence
$$0\lxr G(K(i))\lxr G(P(i))\lxr G(\Delta(i))\lxr 0$$
in $R_{h}[x]/\langle x^{2}\rangle\mbox{-}{\rm mod}$ such that $G(K(i))\in \mathcal{F}(G(\Delta(\vartriangleright i)))$ and $G(\Delta(i))$ has composition factors $G(S(j))$ with $j\ntrianglelefteq i$. Since we see from  the first claim that  $\{G(P_{i})|i\in \Lambda\}$ is the isomorphism class of indecomposable projective $R_{h}[x]/\langle x^{2}\rangle$-modules, it follows that $\{G(\Delta(i))|i\in \Lambda\}$ are the standard $R_{h}[x]/\langle x^{2}\rangle$-modules.
On the other hand, if $R_{h}[x]/\langle x^{2}\rangle$ is a quasi-hereditary algebra with standard modules $\{\Delta^{\prime}(i)|i\in \Lambda\}$. We can prove that  $\{F(\Delta^{\prime}(i))|i\in \Lambda\}$ are the standard $R$-modules similarly to the above arguments.

\vskip 5pt

Thus $R_{h}[x]/\langle x^{2}\rangle$ is a quasi-hereditary algebra if and only if $R$ is a quasi-hereditary algebra.
\end{proof}
\end{thm}

\vskip 10pt

\section{\bf The derived category of $R_{h}[x]/\langle x^{2}\rangle$}

In the section, we give a close relation between the bounded derived category of $R_{h}[x]/\langle x^{2}\rangle$ and that of $R$.
As a consequence,  their singularity categories are also described.

\vskip 10pt

Recall from \cite{H88} that {\it the  bounded derived category} $D^{b}(R\mbox{-}{\rm mod})$ of $R$ is given by Verdier localisation $D^{b}(R\mbox{-}{\rm mod}) =Q^{-1}K^{b}(R\mbox{-}{\rm mod})$, where $Q$ is the class of all quasi-isomorphisms. Furthermore, {\it the singularity category} $D_{sg}(R)$ of $R$ is defined to be the triangulated quotient
$D_{sg}(R)=D^{b}(R\mbox{-}{\rm mod})/K^{b}(R\mbox{-}{\rm proj})$ with respect to the homotopy category of bounded complexes of projective modules.

\vskip 10pt

\begin{thm}\  The adjoint pairs $(F,G)$ and $(G,F)$ induce the adjoint pairs of triangle functors, still represented by $(F,G)$ and $(G,F)$ again,  between their respective bounded derived categories as follows:
\[
\xymatrix@C=0.5cm{
&&&
D^{b}(R_{h}[x]/\langle x^{2}\rangle\mbox{-}{\rm mod}) \ar[rrr]^{F}   &&&
D^{b}(R\mbox{-}{\rm mod}) \ar @/_1.5pc/[lll]_{G}  \ar @/^1.5pc/[lll]^{G}
 }
\]
Furthermore, there is also the induced adjoint triple between singularity categories:
\[
\xymatrix@C=0.5cm{
&&&
D_{sg}(R_{h}[x]/\langle x^{2}\rangle) \ar[rrr]^{\widehat{F}}   &&&
D_{sg}(R) \ar @/_1.5pc/[lll]_{\widehat{G}}  \ar @/^1.5pc/[lll]^{\widehat{G}}
 }
\]
\begin{proof}\ Since the functors $F$ and $G$ are exact and preserve projective modules from Lemma~\ref{adjoint},
it follows that $F$ and $G$ induce the triangle functors, still denoted by $F$ and $G$, among their bounded derived categories
and their singularity categories.
\end{proof}
\end{thm}

\vskip 20pt

\section{\bf The kernel of restriction on singularity categories}
We continue with the two-coefficient matrix ring of Section 2. Put
\[
 A=H_2(R)=\left\{\left(\begin{matrix}a&b\\0&a\end{matrix}\right)
 :a,b\in R\right\},\qquad
 \varepsilon=\left(\begin{matrix}0&1\\0&0\end{matrix}\right).
\]
Here $R$ is a commutative Artin algebra as before. We work directly with matrix multiplication. The arguments below only use restriction $F$ and the explicit action on $G(N)$ from Section 2. They do not require any adjunction involving $G$.

An $A$-module $X$ is a pair $(P,d)$, where $P=F(X)$ and $d$ is the action of $\varepsilon$, so that $d^2=0$. A morphism $f:(P,d)\to(Q,e)$ satisfies $ef=fd$. In this notation $G(N)=(N,0)$. This is the differential module interpretation used in \cite{WeiDiff}. We also use
\[
 T(N)=A\otimes_R N=(N\oplus N,\partial),\qquad
 \partial(x,y)=(0,x),\qquad \sigma(P,d)=(P,-d).
\]
Since $A$ is free over $R$, restriction takes projectives to projectives. It induces $\widehat F:D_{sg}(A)\to D_{sg}(R)$. We study the full triangulated subcategory
\[
 \mathcal K_R=\{Z\in D_{sg}(A)\mid\widehat F(Z)\simeq0\}.
\]
This records which singular objects become perfect upon forgetting the second coefficient.

\vskip 10pt
\subsection{\bf Projective underlying modules and periodicity}
Let $\mathcal E_R$ be the full subcategory of $A\mbox{-}{\rm mod}$ consisting of the pairs $(P,d)$ with $P$ projective over $R$. We give it the inherited exact structure. Its short exact sequences split over $R$.

\begin{lem}\label{more:sequence}
For $X=(P,d)$ there is a natural short exact sequence
\begin{equation}\label{more:rel}
 0\longrightarrow \sigma X \stackrel{i}{\longrightarrow} T(P)
 \stackrel{\pi}{\longrightarrow} X\longrightarrow0,
 \qquad i(z)=(-dz,z),\quad \pi(x,y)=x+dy.
\end{equation}
The category $\mathcal E_R$ is Frobenius. Its projective-injective objects are the summands of the $T(P)$ with $P$ projective over $R$.
\end{lem}
\begin{proof}
The equations $\partial i=i(-d)$ and $\pi\partial=d\pi$ follow from $d^2=0$, and the kernel of $\pi$ is the displayed image. For $Y=(Q,e)$ the two correspondences
\[
\begin{split}
 {\rm Hom}_R(P,Q)&\longrightarrow {\rm Hom}_A(T(P),Y),
       \quad a\longmapsto[(x,y)\mapsto ax+eay],\\
 {\rm Hom}_R(Q,P)&\longrightarrow {\rm Hom}_A(Y,T(P)),
       \quad b\longmapsto[z\mapsto(bez,bz)]
\end{split}
\]
are bijective by evaluation on the first summand and projection onto the second, respectively. Thus $T(P)$ is projective and injective for the indicated exact structure when $P$ is projective. The category is extension closed, and \eqref{more:rel} applied to $X$ and $\sigma X$ gives enough projectives and injectives. Splitting these sequences for projective or injective objects proves the assertion about summands.
\end{proof}

\begin{thm}\label{more:kernel}
The stalk complex functor induces a triangle equivalence
\[
 \underline{\mathcal E_R}\ \stackrel{\sim}{\longrightarrow}\ \mathcal K_R.
\]
For $X=(P,d)$ and $Y=(Q,e)$ in $\mathcal E_R$ and every integer $j$ one has
\begin{equation}\label{more:hom}
 {\rm Hom}_{D_{sg}(A)}(X,Y[j])\cong
 \frac{\{f\in{\rm Hom}_R(P,Q)\mid (-1)^jef=fd\}}
 {\{(-1)^jeh+hd\mid h\in{\rm Hom}_R(P,Q)\}} .
\end{equation}
The suspension on $\mathcal K_R$ corresponds to $\sigma$. Its square is naturally isomorphic to the identity as an additive functor.
\end{thm}
\begin{proof}
By \cite[Theorem 1.1]{WeiDiff}, each object of $\mathcal E_R$ is Gorenstein-projective over $A$. For a direct proof, splice \eqref{more:rel} for $X$ and $\sigma X$ in both directions. This gives an exact complex of projective $A$-modules which remains exact under $\operatorname{Hom}_A(-,L)$ for every projective $L$, by Lemma~\ref{more:sequence} and the fact that $L$ is a summand of some $T(R^m)$. The stable inclusion into the stable category of Gorenstein-projectives is fully faithful, since both categories factor out precisely the maps through projective $A$-modules. It is triangulated by the inherited exact structure and the common projective-injectives. The embedding of \cite[Proposition 3.5]{ChenRel} applies since $A$ is Artinian. Its restriction gives a fully faithful triangle functor into $\mathcal K_R$.

For density, represent $Z\in\mathcal K_R$ by a bounded above projective resolution $L^\bullet$ with bounded cohomology. Choose $b$ below all nonzero cohomology. The subcomplex in degrees strictly above $b$ is bounded projective. Its quotient has sole possible cohomology $M={\rm Coker}(L^{b-1}\to L^b)$ in degree $b$. Thus $Z\simeq M[-b]$ in $D_{sg}(A)$. Since $FM$ is zero in $D_{sg}(R)$, its stalk is perfect, so it has finite projective dimension. Take $s\ge0$ sufficiently large. Restricting the first $s$ steps of a projective resolution of $M$ shows that $F(\Omega_A^s M)$ is projective. Now
\[
 Z\simeq(\Omega_A^s M)[s-b],
\]
which belongs to the image because the latter is closed under shifts.

Applying \eqref{more:rel} to $\sigma X$ identifies the suspension of $X$ naturally with $\sigma X$. A composite $X\to T(L)\to Y$ has the form $abd+eab$ by the two bijections in the lemma. Conversely $hd+eh$ factors through $T(P)$ by taking $b=1_P$ and $a=h$. Replacing $e$ by $(-1)^je$ gives \eqref{more:hom}.
\end{proof}

\begin{cor}\label{more:ext}
For $X=(P,d)\in\mathcal E_R$, any $A$-module $Y=(Q,e)$ and $j\ge1$, the quotient on the right of \eqref{more:hom} also computes $\operatorname{Ext}_A^j(X,Y)$. In particular, if $P$ is projective over $R$, then
\[
 {\rm Ext}_A^j(G(P),Y)\cong
 {\rm Hom}_R(P,\ker e/{\rm Im}\,e),\qquad j\ge1.
\]
\end{cor}
\begin{proof}
The resolution in the preceding proof has successive syzygies $\sigma^j X$. Dimension shifting gives maps $\sigma^j X\to Y$ modulo those extending over $T(P)$ along $z\mapsto((-1)^jdz,z)$. The latter maps are $(-1)^jhd+eh$, giving the same subgroup as in \eqref{more:hom}. Set $d=0$ and use exactness of $\operatorname{Hom}_R(P,-)$.
\end{proof}

\vskip 20pt
\section{\bf Indecomposable objects and the second coefficient}

Assume first that $(R,\mathfrak m,k)$ is a commutative Artin local ring. A pair $(R^r,d)$ is called minimal if $d(R^r)\subseteq\mathfrak m R^r$. Write $\overline f$ for reduction of a matrix modulo $\mathfrak m$.

\begin{lem}\label{more:min}
Every object of $\mathcal K_R$ admits a minimal representative. Two minimal representatives are isomorphic in $\mathcal K_R$ precisely when their differential matrices are conjugate over $R$.
\end{lem}
\begin{proof}
By Theorem~\ref{more:kernel} it suffices to consider a finite free underlying module $P$. If $\overline d\ne0$, choose $x$ with $\overline{dx}\ne0$. Then $\bar x,\overline{dx}$ are independent by $\overline d^2=0$ and lift to part of a basis. Their span over $R$ gives a copy of $T(R)$ with free quotient. The inclusion splits in $\mathcal E_R$ by Lemma~\ref{more:sequence}. Removing this summand and repeating gives minimality. If $f$ is a stable isomorphism between minimal pairs, choose a stable inverse $g$. By \eqref{more:hom} both $gf-1$ and $fg-1$ reduce to zero. Hence $\overline f$ is invertible, so $f$ is an invertible matrix over $R$ and intertwines the differentials. The converse is immediate.
\end{proof}

\begin{thm}\label{more:matrix}
Suppose $\mathfrak m\ne0$. Choose linearly independent $t_1,\ldots,t_c$ in the $k$-space $\operatorname{soc} R$. To a tuple $B=(B_1,\ldots,B_c)$ of $r$ by $r$ matrices over $k$ associate
\[
 X_B=(R^r,d_B),\qquad d_B=\sum_{\ell=1}^c t_\ell\widetilde B_\ell ,
\]
where tildes denote arbitrary lifts to $R$. Then the following hold.
\begin{enumerate}
\item[(1)] $X_B\simeq X_C$ in $\mathcal K_R$ if and only if the tuples are simultaneously similar over $k$.
\item[(2)] For $r>0$, $X_B$ is indecomposable in $\mathcal K_R$ if and only if $k^r$ has no nontrivial direct sum decomposition into common invariant subspaces for the $B_\ell$.
\item[(3)] $X_B[1]\simeq X_{-B}$. Thus the least positive period of a nonzero $X_B$ is one or two according as $B$ is or is not simultaneously similar to $-B$.
\end{enumerate}
If $\mathfrak m^2=0$ and the $t_\ell$ form a basis of $\mathfrak m$, these tuples account for every object of $\mathcal K_R$ up to isomorphism.
\end{thm}
\begin{proof}
Since $\operatorname{soc} R\subseteq\mathfrak m$ and $\mathfrak m t_\ell=0$, the expression is independent of lifts and $d_B^2=0$. The equation $fd_B=d_C f$ is equivalent to $\overline f B_\ell=C_\ell\overline f$ for all $\ell$. Every invertible matrix over $k$ lifts to an invertible matrix over $R$. Lemma~\ref{more:min} gives (1).

Reduction gives a surjective ring map from the stable endomorphism ring of $X_B$ onto the common centralizer of the $B_\ell$. Indeed the denominator of \eqref{more:hom} reduces to zero, and every intertwiner lifts. The kernel is nilpotent since a product of sufficiently many matrices over $\mathfrak m$ vanishes. A decomposition into two nonzero objects gives a nontrivial idempotent, whose reduction is neither zero nor one by nilpotence applied to the idempotent and its complement. Its image and kernel give the desired invariant decomposition. Conversely, a common block decomposition gives a direct sum of two nonzero minimal pairs by (1) and Lemma~\ref{more:min}. This proves (2). The shift formula follows from Theorem~\ref{more:kernel}. For $\mathfrak m^2=0$ every minimal matrix has entries in the indicated span, proving the last assertion.
\end{proof}

\begin{cor}\label{more:type}
For a nonzero commutative Artin ring $R$, the category $\mathcal K_R$ has only finitely many isomorphism classes of indecomposable objects if and only if $R$ is semisimple. In this case their number is the number of simple $R$-modules.
\end{cor}
\begin{proof}
The decomposition of $R$ into local factors induces the corresponding product decompositions of $A$, the module categories and the kernel, by the central idempotents. Over a field every minimal differential is zero, giving exactly one indecomposable. For a nonfield local factor take $c=1$ and let $B_1$ be a single nilpotent Jordan block of size $r$ for each $r\ge1$. Its centralizer is $k[z]/(z^r)$, since the block makes $k^r$ cyclic over $k[z]$ with annihilator $(z^r)$. This local ring has no nontrivial idempotents. Theorem~\ref{more:matrix} gives pairwise nonisomorphic indecomposables of unbounded underlying rank, even for finite $k$.
\end{proof}

\subsection{\bf Objects undetected by the constant coefficient module}
\begin{prop}\label{more:detect}
Let $R=k[t]/(t^2)$ for a field $k$. For square matrices $B,C$ over $k$ of sizes $r,s$, respectively, put $X_B=(R^r,tB)$ and $X_C=(R^s,tC)$. For each integer $j$ define
\[
 L_j:\operatorname{Mat}_{s\times r}(k)\longrightarrow
 \operatorname{Mat}_{s\times r}(k),\qquad
 H\longmapsto (-1)^j CH-HB.
\]
Then
\[
 \dim_k{\rm Hom}_{D_{sg}(A)}(X_B,X_C[j])
 =\dim_k\ker L_j+\dim_k\ker L_{j+1}.
\]
In particular the full subcategory of $\mathcal K_R$ defined by
$\operatorname{Hom}_{D_{sg}(A)}(G(R),Z[j])=0$ for all $j\in\mathbb Z$
consists precisely of the minimal representatives $X_C$ with $C$ invertible, up to isomorphism, including the zero object with rank zero.
\end{prop}
\begin{proof}
Write $f=f_0+tf_1$ over $k$. The numerator of \eqref{more:hom} requires $L_j(f_0)=0$ and leaves $f_1$ arbitrary. Its denominator is $t\,{\rm Im}\,L_{j+1}$, since a change of overall sign does not change the image. Rank-nullity yields the formula. Now $G(R)$ corresponds to the one by one zero matrix. The dimension in question is $2\dim_k\ker C$. Apply the last assertion of Theorem~\ref{more:matrix}.
\end{proof}

\begin{exam}
Take $X=(R,t)$ over $R=k[t]/(t^2)$. The pair $X$ is nonzero in $\mathcal K_R$ by minimality, although $\ker t=tR={\rm Im}\,t$. All maps from $G(R)$ to every shift of $X$ vanish. Thus $G(R)$ does not generate $\mathcal K_R$ as a thick subcategory, since the objects $W$ satisfying $\operatorname{Hom}(W,X[j])=0$ for all $j$ form a thick subcategory excluding $X$. If the characteristic is different from two, the one by one matrices $(1)$ and $(-1)$ are not similar, so $X$ has exact period two. In characteristic two its period is one.
\end{exam}

\end{document}